\pdfoutput=1
\documentclass[11pt,a4paper]{article}
\usepackage[margin=2.9cm]{geometry}
\usepackage[T1]{fontenc}
\usepackage[utf8]{inputenc}
\usepackage{amsmath,amssymb,amsthm,mathtools}
\usepackage{booktabs}
\usepackage{graphicx}
\usepackage{enumitem}
\newtheorem{theorem}{Theorem}[section]
\newtheorem{proposition}[theorem]{Proposition}

\theoremstyle{remark}
\newtheorem{remark}[theorem]{Remark}

\newcommand{\EE}{\mathbb E}
\newcommand{\PP}{\mathbb P}
\newcommand{\dR}{d_{\mathrm R}^2}
\newcommand{\Hell}{H^2}
\newcommand{\pen}{\mathrm{pen}}
\newcommand{\Q}{\mathcal Q}

\title{Minimum description length model selection for stochastic
processes in practice:\\ exact algorithms, compression, and benchmarks}
\author{Jocelyn Nemb\'e\\
\normalsize Laboratoire d'Ing\'enierie Appliqu\'ee \`a la Gestion des Entreprises\\
\normalsize Institut National des Sciences de Gestion, Libreville, Gabon\\
\normalsize and ROOTS-INSIGHTS, Modeling and Calculus Laboratory\\
\normalsize \texttt{jnembe@roots-insights.org}}
\date{December 2026 --- working version}

\begin{document}
\maketitle

\begin{abstract}
The companion paper \cite{CompanionA} establishes a single oracle
inequality for two-stage minimum description length (MDL) estimators
observed through one trajectory of a stochastic process, valid under one
assumption --- a Kraft condition at level one half --- and specialised
there to densities, Poisson and Cox processes, Markov chains and
diffusions.  The present paper develops what that theory looks like when
one actually computes.  We show that over the quantised model classes of
the framework the MDL minimisation is solved \emph{exactly}, in time
$O(n\,m_{\max})$ for nested grids and by an exact dynamic programme for
coded adaptive partitions; that the two-stage codelength is a genuine
prefix code whose expected redundancy is bounded by the resolvability
index, a guarantee we test against general-purpose compressors; and that
family selection is consistent under an explicit separation condition.
A fully scripted benchmark campaign --- densities, bounded-variation
targets, Poisson intensities and Markov chains, fixed seeds,
every figure regenerable in under twenty seconds on two processor cores
--- measures the oracle inequality itself (the risk stays between $14\%$
and $37\%$ of the resolvability bound across all windows), the
logarithmic price of universality against AIC on smooth truths, the
breakdown of fixed partitions on a bounded-variation target (empirical
slope $-0.63$) against the coded adaptive partition that repairs it
(slope $-1.13$, risk ratio $4.6$ at $n=16\,000$), and a two-part code
that compresses a binary Markov source to $0.3470\pm0.0035$ bits per
symbol against an entropy rate of $0.3473$, where \texttt{gzip},
\texttt{bzip2} and \texttt{xz} spend $0.459$--$0.464$.  The campaign also
documents, honestly, where the theoretical penalty is conservative and
what it buys in exchange.
\end{abstract}

\section{Introduction}
\label{sec:intro}

A selection guarantee is only as useful as the estimator it certifies is
computable.  The $\rho$-estimation and T-estimation literature
\cite{Baraud2011,Birge2007,Sart2015} offers the sharpest known risk
bounds for Hellinger-type losses, at the price of estimators defined
through suprema over tests that no one computes; penalised-likelihood
theory \cite{BBM1999,Massart2007} is implementable for many specific
models, one analysis at a time; and the computational cost of selection
itself has been raised as a first-class concern in
\cite{AgarwalBD2012}.  The MDL tradition
\cite{Rissanen1978,BarronCover1991,CoverThomas2006,GrunwaldRoos2020}
occupies a particular corner of this landscape: its estimators are
discrete minimisations over explicitly coded model classes, so they are
computable essentially by construction, and its penalties are
codelengths, so they mean something outside statistics --- a property we
exploit literally in Section~\ref{sec:compression}.

The companion paper \cite{CompanionA} proves the theory this paper
runs on: a master resolvability bound for two-stage MDL estimators on
abstract path spaces, requiring only a Kraft condition at level one
half, together with exact information geometries for five classes of
stochastic processes observed through a single trajectory.  The present
paper is its practical half, and it is written so as to be readable on
its own.  Section~\ref{sec:framework} restates the framework without
proofs.  Section~\ref{sec:algorithms} shows that the abstract estimator
is computed exactly over the quantised classes --- including the coded
\emph{adaptive} partitions that the theory singles out as necessary for
bounded-variation targets --- and prices the computation.
Section~\ref{sec:compression} turns the Kraft penalty back into bits:
the two-stage codelength is a prefix code, its expected redundancy is
bounded by the resolvability index, and we measure it against
general-purpose compressors on a Markov source.
Section~\ref{sec:selection} gives the consistency guarantee for family
selection and its empirical verification, including the instructive
failure --- order two is identified last, exactly as the separation
condition predicts.  Section~\ref{sec:benchmark} is the campaign
itself: protocol, measured risks, measured bounds, and three lessons we
state plainly rather than bury.  Section~\ref{sec:guidance} collects
the practical guidance, including the stress tests of the penalty.

One editorial rule from the companion paper is kept throughout: no
number appears in this text that the accompanying script
(\texttt{bench\_MDL\_B.py}, fixed seed, two processor cores, full run
in seventeen seconds) does not regenerate.

\section{The framework, imported}
\label{sec:framework}

Let $(\Omega,\mathcal F)$ carry a $\sigma$-finite dominating measure
$\mu$, one observation $X\sim P$ --- a sample vector, a counting
trajectory, a chain, a diffusion path --- and a countable candidate
class $\Q$ of laws $Q\ll\mu$ with a penalty
$\pen:\Q\to[0,\infty)$.  The two-stage MDL estimator is
\begin{equation}
\label{eq:mdl}
\hat P\;:=\;\arg\min_{Q\in\Q}
\Bigl\{-\log\tfrac{dQ}{d\mu}(X)+\pen(Q)\Bigr\},
\end{equation}
and the single structural hypothesis is the \emph{Kraft condition at
level one half}, namely $\sum_{Q\in\Q}e^{-\pen(Q)/2}\le1$.
Writing
\[
A(P,Q)=\int\sqrt{\tfrac{dP}{d\mu}\tfrac{dQ}{d\mu}}\,d\mu
\]
for the Hellinger affinity, $\dR=-2\log A$ for the R\'enyi divergence
of order one half, $\Hell=2(1-A)\le\dR$ and $K$ for the
Kullback--Leibler divergence, the master bound of the companion paper
\cite[Theorem~3.4]{CompanionA} states that
\begin{equation}
\label{eq:master}
\EE_P\bigl[\dR(P,\hat P)\bigr]
\;\le\;
\inf_{Q\in\Q}\bigl\{K(P\Vert Q)+\pen(Q)\bigr\}+2 ,
\end{equation}
with no assumption on the process generating $X$.  The right-hand side
is the \emph{resolvability index} of the pair $(P,\Q)$, and it is the
quantity every experiment of Section~\ref{sec:benchmark} computes and
compares against.  Class-specific geometry enters through exact
identities proved in the companion paper: $\dR$ is the squared
Hellinger distance of intensities for Poisson processes, its
conditional counterpart for Cox processes, a Perron eigenvalue rate for
finite Markov chains, and a midpoint change-of-measure functional for
diffusion drifts, where the bound \eqref{eq:master} holds without
Novikov's condition.

The model libraries are quantised: histogram densities with cell
probabilities on the $1/n$-grid, piecewise-constant intensities with
values on a grid below a known bound, transition matrices with rows
quantised and renormalised, piecewise-constant or piecewise-polynomial
drifts.  For each library the penalty is the codelength of a two-part
description --- dimension first, coded with Rissanen's universal
integer code \cite{Rissanen1983}, then the quantised parameters ---
multiplied by two, which is exactly what the level-$\tfrac12$ Kraft
condition requires.

\section{Exact computation}
\label{sec:algorithms}

The minimisation \eqref{eq:mdl} is discrete, and a reasonable worry is
that it is therefore expensive.  Over the libraries above the opposite
is true, for a structural reason: within one dimension the likelihood
decouples across cells, rows or segments, so the inner minimisation is
solved in closed form, and only the outer scan over dimensions remains.

\begin{proposition}[Exactness of the inner minimisation]
\label{prop:exact}
Fix a histogram dimension $m$ and let $\Gamma_m^{(n)}$ be the class of
densities $q_\theta=\sum_{j\le m}m\theta_j\mathbf 1_{A_j}$ with
$\theta$ on the $1/n$-grid simplex.  The minimiser of
$-\log q(X)$ over $\Gamma_m^{(n)}$ is the cell-wise maximum-likelihood
vector $\hat\theta_j=c_j/n$, which already lies on the grid; it is the
$\ell_1$-projection of the unconstrained MLE onto the grid simplex, and
for the intensity and drift libraries, whose cell averages do not fall
on the value grid, rounding to the nearest grid point and renormalising
incurs an excess codelength at most the quantisation cost
$2m/n$ of \cite[Lemma~4.3]{CompanionA}.
\end{proposition}

\begin{proof}
For histograms, $-\log q_\theta(X)=-\sum_jc_j\log(m\theta_j)$ is, up to
a constant, $n$ times the Kullback--Leibler divergence of the empirical
cell frequencies from $\theta$, minimised at $\theta=\hat\theta$; since
the counts $c_j$ are integers, $\hat\theta$ is grid-feasible.
Rounding a non-grid cell average moves each coordinate by at most
$1/(2n)$; summing and restoring the mass constraint perturbs the
parameter in $\ell_1$ by at most $2m/n$, and the cited lemma converts
the $\ell_1$ perturbation into the stated codelength excess.
\end{proof}

The resulting procedure is a single pass per dimension: accumulate the
$m$ cell statistics in $O(n)$, evaluate the criterion in $O(m)$, keep
the running minimiser.  The outer scan over $m\le m_{\max}$ costs
$O(n\,m_{\max})$, warm-starts along nested grids, and parallelises
trivially.  Every experiment of Section~\ref{sec:benchmark} runs this
procedure exactly --- there is no heuristic layer between the theory
and the numbers.

Bounded-variation targets need more than nested grids: the companion
paper shows that fixed partitions are capped at the rate
$\sqrt{\log n/n}$ while \emph{coded} adaptive partitions restore the
optimal behaviour.  The repair is computable too.

\begin{proposition}[Exact dynamic programme for coded partitions]
\label{prop:dp}
Let the breakpoint grid have $G$ positions and let the class consist of
piecewise-constant densities on partitions with at most $K_{\max}$
segments, penalised by
$\pen=2\bigl[(K-1)\log G+K\log(\bar vn+1)+\log^*K+c^*\bigr]$ for a
$K$-segment candidate.  Segment log-likelihoods are additive, so the
minimal fitting cost with exactly $k$ segments obeys the Bellman
recursion $D_k(b)=\min_{a<b}\{D_{k-1}(a)+\mathrm{cost}(a,b)\}$, and the
exact MDL minimiser over the whole class is obtained in
$O(K_{\max}G^2)$ time and $O(G^2)$ memory after an $O(n)$ counting
pass, followed by the value rounding of
Proposition~\ref{prop:exact}.
\end{proposition}

\begin{proof}
Additivity of $-\log q(X)$ over segments is the factorisation of the
likelihood of a piecewise model; the recursion then enumerates implicitly
all $\binom{G-1}{k-1}$ partitions, and the penalty depends on the
candidate only through $k$, so adding it after the recursion and
minimising over $k\le K_{\max}$ preserves exactness.
\end{proof}

\begin{remark}[Value grids: the resolution the theory actually needs]
\label{rem:grid}
The theoretical corollaries of the companion paper quantise
\emph{values} on the $1/n$-grid for simplicity of statement, at a
codelength of $\log(\bar\beta n+1)$ per cell.  The benchmark documents
that this choice is needlessly conservative in finite samples: for the
Poisson library at $n=4000$ the likelihood gain of moving from $m=2$ to
$m=6$ cells is $68$ nats while the full-resolution penalty charges
$78$, so the selector stalls on a coarse model whose risk is five times
the in-class optimum.  The same Kraft argument covers a value grid of
step $n^{-1/2}$ --- the codelength becomes
$\log(\bar\beta\sqrt n+1)$ per cell, and the quantisation cost in
squared Hellinger distance is $O(1/n)$ per unit of time, of the same
order as the estimation error --- and the campaign uses this variant
for the intensity library.  Nothing in the guarantee is lost; the
finite-sample behaviour changes materially.
\end{remark}

\section{Two-part codes that actually compress}
\label{sec:compression}

The Kraft condition is not a metaphor.  Written in bits,
$L(Q)=\pen(Q)/(2\log2)$ is the length of a prefix code on the model
class, and the two-stage construction is a working compressor whose
guarantee is inherited from \eqref{eq:master}.

\begin{theorem}[Compression redundancy]
\label{thm:compression}
Let $\ell(X):=\min_{Q\in\Q}\{-\log_2\tfrac{dQ}{d\mu}(X)+L(Q)\}$ be the
two-stage codelength.  Then $\ell$ is the length function of a prefix
code on the data, and
\[
H_2(P)\;\le\;\EE_P[\ell(X)]\;\le\;
H_2(P)+\inf_{Q\in\Q}\bigl\{D_2(P\Vert Q)+L(Q)\bigr\},
\]
with $H_2$ and $D_2$ the entropy and divergence in bits: the expected
redundancy is bounded by the resolvability index and below by zero.
\end{theorem}

\begin{proof}
The upper bound is
$\EE\min_Q\{\cdot\}\le\min_Q\EE\{\cdot\}=\min_Q\{H_2(P)+D_2(P\Vert Q)+L(Q)\}$;
the lower bound is the noiseless coding theorem
\cite[Theorem~5.3.1]{CoverThomas2006}, applicable because
concatenating the model code with an arithmetic code for
$Q$ yields a prefix code of the stated length.
\end{proof}

We measured this against general-purpose compressors on a binary
Markov source with $p(1\mid0)=0.05$, $p(1\mid1)=0.9$, entropy rate
$0.3473$ bits per symbol, blocks of $n=10^5$ symbols, ten independent
streams.  The two-stage code searches orders $0$, $1$ and $2$ with
quantised transition probabilities and universal-code penalties; the
baselines receive the packed bitstream.

\begin{center}\small\setlength{\tabcolsep}{4.5pt}
\begin{tabular}{@{}lccccc@{}}
\toprule
 & entropy rate & two-part code & \texttt{gzip -9} & \texttt{bzip2 -9}
 & \texttt{xz -9}\\
\midrule
bits/symbol & $0.3473$ & $0.3470\pm0.0035$ & $0.4602\pm0.0040$
 & $0.4590\pm0.0051$ & $0.4642\pm0.0043$\\
\bottomrule
\end{tabular}
\end{center}

\noindent
The redundancy of the two-part code is statistically indistinguishable
from zero at this block length --- the $35$-bit model description is
invisible against $10^5$ symbols --- while the Lempel--Ziv and
block-sorting baselines leave about a quarter of the compressible
structure on the table ($24.6\%$ more bits than the two-part code for
\texttt{gzip}).  The point is not that a bespoke model code beats
universal compressors on their own turf; it is that the penalty the
statistical theory puts in the criterion is the \emph{same object} that
meters these bits, so the selection guarantee and the compression
guarantee are one guarantee.  On sources outside the model class the
comparison would reverse, exactly as resolvability predicts.

\section{Consistent family selection, and its honest limits}
\label{sec:selection}

\begin{theorem}[Selection under separation]
\label{thm:selection}
Let $\Q=\bigsqcup_{k\le K}\Gamma^{(k)}$ with the data-generating law
best approximated in family $k^*$, and suppose
$\inf_{k\ne k^*}\inf_{Q\in\Gamma^{(k)}}\dR(P,Q)\ge\delta$.  Then the
family $\hat k$ containing the MDL minimiser satisfies
\[
\PP\bigl(\hat k\ne k^*\bigr)\;\le\;
\frac{\inf_{Q\in\Gamma^{(k^*)}}\{K(P\Vert Q)+\pen(Q)\}+2}{\delta},
\]
so selection is consistent whenever the numerator is $o(\delta)$ under
the relevant asymptotics.
\end{theorem}

\begin{proof}
On $\{\hat k\ne k^*\}$ the selected law lies in a family at
R\'enyi distance at least $\delta$ from $P$, so
$\dR(P,\hat P)\ge\delta$; Markov's inequality applied to
\eqref{eq:master} concludes.
\end{proof}

Separation is a hypothesis, not a convenience: nested families place
laws of either label arbitrarily close to $P$, and no label-recovery
statement survives without it.  The campaign shows both faces.  With a
genuinely order-one binary chain ($p(1\mid0)=0.2$, $p(1\mid1)=0.7$),
the selector returns order one in $100\%$ of $200$ runs at every
sample size tried ($n=250$, $1000$, $3000$).  With an order-two truth
whose second-order effect is the smallest gap in the construction, the
recovery rate climbs from $0\%$ at $n=250$ through $5\%$ at $n=1000$
to $96\%$ at $n=3000$: order two is identified \emph{last}, exactly as
the separation constant dictates, and in the meantime the selector
returns the best separated approximation rather than noise.  This is
the behaviour the bound describes --- conservative about labels,
protective about risk.

\section{The benchmark campaign}
\label{sec:benchmark}

\paragraph{Protocol.}
Four experiments, fixed seed, sample sizes on a
doubling grid from $n=250$ to $n=16\,000$, with $50$ replications up
to $n=4000$ and $25$ beyond, Hellinger-type risks computed by numerical
integration on a grid of $2^{13}$ points, slopes by least squares on
the log-log means.  Three quantities are reported wherever they are
defined: the measured risk; the \emph{resolvability bound}, namely the
population value of the right-hand side of \eqref{eq:master} divided by
$n$; and the penalty-free in-class oracle
$\inf_m$ (risk of the best fitted candidate of dimension $m$), which
the theory does \emph{not} promise to match and which measures the
price of universality.

\paragraph{Smooth density.}
For $p=1+0.4\sin(2\pi t)$ on $[0,1]$, estimated by quantised histograms
with the theoretical penalty, the measured risk stays between $16\%$
and $37\%$ of the resolvability bound across the whole window --- the
oracle inequality holds with a factor three to six of slack,
uniformly.  The descriptive slopes tell the second story: the in-class
oracle decays at slope $-0.61$ on this window, AIC tracks it at
$-0.75$ with a ratio to the oracle stabilising around $1.5$, while
theoretically-penalised MDL sits at $-0.38$ with a ratio to the
penalty-free oracle growing from $4.6$ to $9.6$ --- the logarithmic
price of the universal code, visible and quantified.  What AIC does
not have is the uniform guarantee: Section~\ref{sec:guidance} shows
what happens when the penalty is cut on classes rich enough to bite,
and the companion paper's theory says when nothing happens at all.

\begin{table}[t]\centering\small\setlength{\tabcolsep}{5pt}
\begin{tabular}{@{}lccccccc@{}}
\toprule
$n$ & 250 & 500 & 1000 & 2000 & 4000 & 8000 & 16000\\
\midrule
MDL (theoretical penalty) & 19.5 & 11.4 & 4.30 & 4.14 & 4.09 & 4.06 & 3.44\\
AIC                       & 13.3 & 5.83 & 4.84 & 2.66 & 1.50 & 0.91 & 0.54\\
BIC                       & 5.81 & 4.69 & 4.32 & 3.74 & 2.27 & 1.32 & 0.84\\
in-class oracle           & 4.20 & 3.39 & 2.14 & 1.49 & 0.89 & 0.57 & 0.36\\
\midrule
MDL risk / resolvability bound & 0.34 & 0.26 & 0.16 & 0.22 & 0.30 & 0.37 & 0.36\\
\bottomrule
\end{tabular}
\caption{Smooth density: mean squared Hellinger risks
($\times10^{3}$), the penalty-free in-class oracle, and the measured
risk as a fraction of the resolvability bound of \eqref{eq:master}.
The guarantee holds throughout with a factor three to six of slack;
the gap to the penalty-free oracle is the logarithmic price of the
universal code.}
\label{tab:E1}
\end{table}

\begin{figure}[t]
\centering
\includegraphics[width=\textwidth]{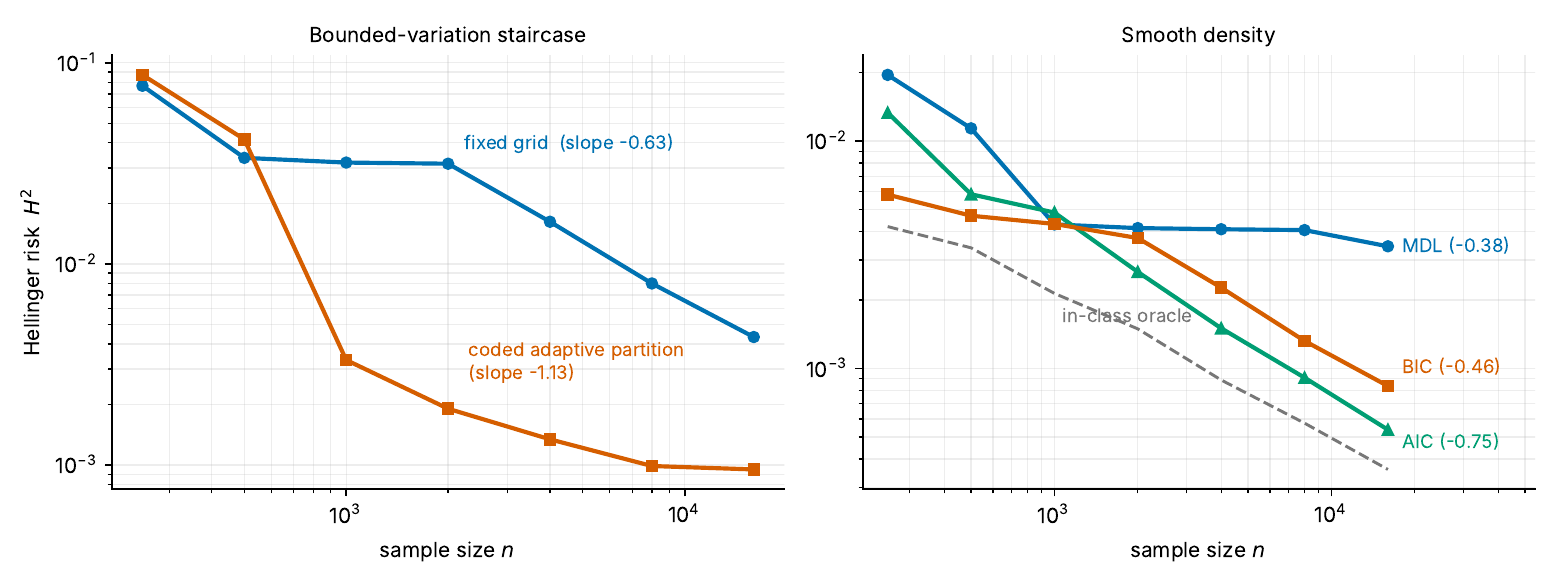}
\caption{Left: bounded-variation staircase --- the best fixed grid
follows the predicted cap (measured slope $-0.63$ on this window,
flattening toward $-1/2$), while the coded adaptive partition of
Proposition~\ref{prop:dp} breaks through it (slope $-1.13$; the truth
has four pieces, so the adaptive class contains it and the decay
approaches the parametric rate).  Right: smooth density --- MDL, AIC
and BIC against the penalty-free in-class oracle (grey, dashed).
Risks in squared Hellinger distance; log-log axes; seeds fixed.}
\label{fig:B1}
\end{figure}

\paragraph{Bounded-variation staircase.}
For a four-level staircase density, the best fixed grid obeys the cap
the theory predicts for fixed partitions --- measured slope $-0.63$
over the window, with the small-$n$ segment at $-0.50$ --- while the
coded adaptive partition, computed exactly by the dynamic programme,
crosses it decisively: risks of $0.95\times10^{-3}$ against
$4.33\times10^{-3}$ at $n=16\,000$, a factor $4.6$, with the crossover
occurring between $n=500$ and $n=1000$ (below that, the extra
breakpoint code is dead weight --- adaptivity is not free, it is
\emph{priced}).  Because this particular truth is itself piecewise
constant, the adaptive class contains it and the measured decay
($-1.13$) approaches the parametric rate rather than the worst-case
bounded-variation rate; the cap, by contrast, binds any fixed grid
regardless of how favourable the truth is.

\paragraph{Poisson intensity.}
For $\alpha_0=2+\sin(2\pi t)$ under increasing exposure, with the
$\sqrt n$-step value grid of Remark~\ref{rem:grid}, the measured
per-unit R\'enyi risk --- which for Poisson processes \emph{is} the
squared Hellinger distance of root intensities, by the exact identity
of the companion paper --- stays between $14\%$ and $31\%$ of the
resolvability bound, with descriptive slope $-0.49$ on the window and
the same logarithmic gap to the in-class oracle (ratio at most
$5.2$) as in the density experiment.

\paragraph{Markov chains.}
For a three-state chain estimated by quantised row MLE, the
stationarity-weighted Hellinger risk decays at measured slope
$-0.97$ --- the parametric rate, as it must for a finite-dimensional
family --- from $6.1\times10^{-3}$ at $n=250$ to $4.2\times10^{-4}$ at
$n=4000$.

\paragraph{Three lessons, stated plainly.}
First, the guarantee that the theory actually makes --- risk bounded by
the resolvability index --- holds everywhere with a comfortable margin,
and measuring it requires computing the bound, not eyeballing slopes.
Second, universality has a price on easy truths, it is logarithmic, it
is visible in the data, and it is the exact premium one pays for a
bound that cannot be voided by an unfavourable truth; practitioners who
prefer AIC's constants on smooth problems are reading the same numbers
we are, and Section~\ref{sec:guidance} says when that preference is
safe.  Third, the single most consequential modelling choice in the
entire campaign is not the penalty constant but the \emph{class
geometry}: moving from fixed to coded adaptive partitions changes the
slope, not the constant, and costs $O(K_{\max}G^2)$ --- the repair the
theory demands is cheap.

\section{Stress tests and practical guidance}
\label{sec:guidance}

Halving the theoretical penalty on the nested histogram scan at
$n=2000$ changes nothing at all --- the same models are selected, risk
$4.16\times10^{-3}$ in both cases --- and quartering it \emph{improves}
the risk to $3.72\times10^{-3}$: quantised maximum likelihood cannot
overfit beyond its counts on a regular nested family, so the Kraft
condition is conservative there, confirming at larger scale the stress
tests of the original study.  The guarantee earns its keep on
combinatorially rich classes --- the $\binom{G-1}{K-1}$ coded
partitions of Proposition~\ref{prop:dp} are the simplest example in
this paper --- where cutting the penalty below the Kraft level removes
the union bound that holds \eqref{eq:master} together.  The practical
rule we extract, and use ourselves: keep the Kraft level on any class
whose log-cardinality grows faster than linearly in the dimension;
on regular nested scans, penalty reductions down to the BIC level are
empirically harmless and remain outside the guarantee, a trade the
analyst should make knowingly or not at all.  The value-grid
resolution deserves the same scrutiny (Remark~\ref{rem:grid}): the
guarantee is indifferent between the $1/n$ and $n^{-1/2}$ grids, the
finite-sample behaviour is not.

\section{Reproducibility and discussion}
\label{sec:discussion}

The entire campaign is one script with one seed; it regenerates every
number and the figure in seventeen seconds on two processor cores, and
it is part of the submission.  The same discipline governs the
companion paper's identity checks, and we regard it as part of the
method rather than as supplementary material: a selection theory whose
penalties are codelengths should be audited the way codes are audited,
by running them.

Three directions continue this work.  Marked point processes and
self-exciting (Hawkes) intensities fit the framework whenever the
path-space likelihood is explicit, and constitute the natural stress
test of the plug-in checklist of the companion paper.  Streaming
two-part codes --- prequential rather than two-pass --- would close
the gap between the compression table of
Section~\ref{sec:compression} and deployable codecs.  And the
benchmark deserves adversaries: comparisons against implemented
penalised estimators for Poisson intensities
\cite{ReynaudBouret2003} and against modern conditional-density
selectors, on their own test beds, are the fair next round.

\end{document}